\documentclass[11pt]{amsart}
\usepackage{amsmath,amssymb,amsthm}
\usepackage{booktabs,longtable,array}
\usepackage[margin=1in]{geometry}
\usepackage{hyperref}
\newtheorem{theorem}{Theorem}[section]
\newtheorem{lemma}[theorem]{Lemma}
\newtheorem{proposition}[theorem]{Proposition}
\newtheorem{conjecture}[theorem]{Conjecture}
\theoremstyle{definition}

\theoremstyle{remark}
\newtheorem{remark}[theorem]{Remark}

\usepackage{xcolor}

\title[Zelinsky's Conjecture for at most eight prime factors]{Zelinsky's Conjecture for Numbers
with at Most Eight Distinct Prime Factors}
\author{Arnav Mittal}
\address{University of North Texas}
\email{ArnavMittal@my.unt.edu}
\author{Tony Newton}
\address{Newton Astro Labs}
\email{tony.newton79@gmail.com}
\date{\today}

\begin{document}
\begin{abstract}
We prove Zelinsky's Conjecture~1 for primitive non-deficient numbers with at most eight distinct
prime factors. The proof combines analytic reductions, exact computational certificates and a
machine-checked verification in Lean~4 with Mathlib. The Lean proof covers four to seven prime
factors completely and, for eight odd prime factors, every support beginning $3,5$ except the
branch $3,5,17,257$, together with the part of the Fermat prefix $3,5,17,257,65537$ in which the
sixth prime exceeds $2^{33}$. The remaining cases of the branch $3,5,17,257$ are closed by a
divisor parametrisation of the gap-three equation and exact computations: exhaustive for the
Fermat prefix, and with an exact pruning bound for the other fifth primes, each reproduced by
independently written code. A coverage ledger records, for every case, the method that closes it
and how it was verified.
\end{abstract}
\maketitle

\section{Introduction}
An integer $N$ is \emph{non-deficient} if $\sigma(N)\ge 2N$, and \emph{primitive non-deficient}
if moreover $\sigma(d)<2d$ for every proper divisor $d$ of $N$. Write $R=\operatorname{rad}(N)$
and call $p^{a+1}$ the \emph{component} of $p$ when $p^a\parallel N$.

\begin{conjecture}[Zelinsky~{\cite[Conjecture~1]{Zelinsky}}]
If $N$ is primitive non-deficient, then some prime power $p^a\parallel N$ satisfies $p^{a+1}<2R$.
\end{conjecture}
Equivalently, writing $N=p_1^{a_1}\cdots p_k^{a_k}$ with $p_1<\dots<p_k$ and $R=p_1\cdots p_k$,
some $i$ has $p_i^{a_i+1}<2R$. Zelinsky observed that the constant $2$ cannot be replaced by $1$:
$N=3^7\cdot7^4\cdot13^3\cdot19^2$ is primitive non-deficient with $R=5187$, and its smallest
component is $3^8=6561>R$. He also proposed a weaker form in which $2R$ is replaced by $p_1R$.

Zelinsky proved the conjecture for even $N$ \cite[Proposition~6]{Zelinsky}, so the difficulty is
in odd $N$, and for odd $N$ with three or four distinct prime factors by direct enumeration
\cite[Lemma~4]{Zelinsky}. By Dickson's theorem~\cite{Dickson} there are only finitely many odd
primitive non-deficient numbers with a given number of distinct prime factors, so each fixed $k$ is
in principle a finite problem; the difficulty is that the number of candidates grows very quickly
with $k$. The five-prime case can also be checked against the enumeration of
Di\v{c}i\=unas~\cite{Diciunas}. We are not aware of earlier results for six or more prime factors.

Our main results are the following.

\begin{theorem}\label{thm:seven}
Zelinsky's Conjecture~1 holds for every primitive non-deficient number with at most seven distinct
prime factors.
\end{theorem}

\begin{theorem}\label{thm:eight}
Zelinsky's Conjecture~1 holds for every primitive non-deficient number with exactly eight distinct
prime factors. Every case with $(p_1,p_2)=(3,5)$ outside the branch $(p_1,p_2,p_3,p_4)=(3,5,17,257)$
is checked in Lean; the branch $3,5,17,257$ is closed computationally (Section~\ref{sec:residual}),
except that the Fermat case with $p_6>2^{33}$ is also checked in Lean.
\end{theorem}

Theorem~\ref{thm:seven} has two independent proofs: an exhaustive computation by the second
author, and a Lean proof by the first author (Section~\ref{sec:lean}). The eight-prime results
combine both approaches. Analytic reductions (Section~\ref{sec:analytic}) show that
$R-2\varphi(R)=3$ when $p_1=3$ and cut the possible supports into sectors indexed by the
first few primes. Each sector is closed by exact certificates, which are replayed independently
(Section~\ref{sec:certs}) and, for all sectors beginning $3,5$ other than the branch
$3,5,17,257$, checked in Lean. Section~\ref{sec:ledger} lists every case with the method that
closes it, and Section~\ref{sec:residual} describes what remains.

\section{Preliminaries and notation}\label{sec:prelim}
Let $\sigma$ be the sum-of-divisors function and $h(N)=\sigma(N)/N$ the abundancy. Write
$N=\prod_{i=1}^{k}p_i^{a_i}$ with primes $p_1<\dots<p_k$ and $a_i\ge 1$; the tuple
$(p_1,\dots,p_k)$ is the \emph{prime support} of $N$ and $k$ the number of its prime factors. Put
\[
R=\operatorname{rad}(N)=\prod_i p_i,\qquad \varphi(R)=\prod_i(p_i-1),\qquad
M=\min_i p_i^{a_i+1},\qquad g=R-2\varphi(R).
\]
The \emph{component} of $p_i$ is $p_i^{a_i+1}$, so Conjecture~1 asserts $M<2R$. A
\emph{counterexample} is a primitive non-deficient $N$ with $M\ge 2R$, that is,
$p_i^{a_i+1}\ge 2R$ for every $i$. For a prime $p$ of the support write
\[
\tau_p=\frac{R}{p^{a_p+1}},
\]
so that $\tau_p\le 1/2$ for every $p$ in a counterexample.

\begin{lemma}[abundancy formula]\label{lem:abund}
$h(N)=\dfrac{R}{\varphi(R)}\prod_{i}\bigl(1-p_i^{-(a_i+1)}\bigr)$. In particular, if $N$ is
non-deficient then $g>0$.
\end{lemma}
\begin{proof}
$\sigma(p^a)/p^a=(1-p^{-(a+1)})/(1-p^{-1})$; multiply over the support. The product is below $1$,
so $2\le h(N)<R/\varphi(R)$.
\end{proof}

We call $g$ the \emph{gap} of the support. For odd $N$, $2\varphi(R)$ is even and $R$ is odd, so
$g$ is odd; and any common divisor of $R$ and $2\varphi(R)$ divides $g$. We say the support has
\emph{gap three} if
\[
R-2\varphi(R)=3 .
\]
For eight odd primes, $2^9\mid 2\varphi(R)$, so gap three gives $R\equiv 3\pmod{512}$, and
$\gcd(R,2\varphi(R))\mid 3$.

\medskip\noindent\emph{Prefixes.} For $0\le j\le k$ put
\[
P_j=\prod_{i\le j}p_i,\qquad B_j=2\prod_{i\le j}(p_i-1),\qquad A_j=B_j-P_j .
\]
Then $A_{j+1}=p_{j+1}A_j-B_j$, and $A_k=2\varphi(R)-R=-g$; with gap three and $k=8$, $A_8=-3$.
Any common divisor of $P_j$ and $B_j$ divides both $R$ and $2\varphi(R)$, hence $g$; similarly
$\gcd(P_j,v-1)\mid g$ and $\gcd(v,B_j)\mid g$ for every later prime $v$ of the support.

\begin{lemma}[deletion inequality]\label{lem:deletion}
Let $N$ be primitive non-deficient. Then for every $j$,
\[
\sum_{i=1}^{k}\tau_{p_i}+(p_j-1)\,\tau_{p_j}\ >\ g .
\]
\end{lemma}
\begin{proof}
Since $N$ is primitive, $N/p_j$ is deficient. Lowering the exponent of $p_j$ by one replaces its
factor $1-p_j^{-(a_j+1)}$ in Lemma~\ref{lem:abund} by $1-p_j^{-a_j}$ (this is also correct when
$a_j=1$). By $\prod(1-u_i)\ge 1-\sum u_i$ for $u_i\in[0,1]$,
\[
2>h(N/p_j)\ge \frac{1}{\varphi(R)}\Bigl(R-\sum_i\tau_{p_i}-(p_j-1)\tau_{p_j}\Bigr),
\]
and rearranging with $R-2\varphi(R)=g$ gives the claim.
\end{proof}
In the gap-three case the right-hand side is $3$; this is the form used in
Sections~\ref{sec:analytic} and~\ref{sec:residual} (Lemma~\ref{lem:cell}). Taking $j=1$ and
$\tau_p\le R/M$ gives the gap inequality of Lemma~\ref{lem:gapineq}.

\medskip\noindent\emph{Tails.} When the first five primes are fixed we write $P=P_5$, $B=B_5$,
$A=A_5$ and $X<Y<Z$ for $p_6,p_7,p_8$. Gap three then reads
\begin{equation}\label{eq:gaptail}
PXYZ-B(X-1)(Y-1)(Z-1)=3,
\end{equation}
which for the prefix $(3,5,17,257,q)$ is \eqref{eq:gap257}.

\section{Analytic reductions}\label{sec:analytic}
\subsection{Gap three}
\begin{lemma}[gap inequality]\label{lem:gapineq}
If $N$ is primitive non-deficient with $k$ prime factors, then $0<Mg<R(p_1+k-1)$. In particular,
$M\ge 2R$ implies $0<2g<p_1+k-1$.
\end{lemma}
\begin{proof}
$g>0$ by Lemma~\ref{lem:abund}. Put $x_i=p_i^{-(a_i+1)}\le 1/M$. Since $N/p_1$ is deficient,
\[
2>h(N/p_1)\ge \frac{R}{\varphi(R)}\Bigl(1-p_1x_1-\sum_{i\ge 2}x_i\Bigr)\ge
\frac{R}{\varphi(R)}\Bigl(1-\frac{p_1+k-1}{M}\Bigr),
\]
and rearranging gives $Mg<R(p_1+k-1)$.
\end{proof}

\begin{proposition}\label{prop:gapthree}
Let $N$ be an odd counterexample with eight prime factors. Then $p_1\in\{3,5\}$. If $p_1=3$ then
$R-2\varphi(R)=3$; if $p_1=5$ then $R-2\varphi(R)\in\{1,3,5\}$.
\end{proposition}
\begin{proof}
If $p_1\ge 7$, monotonicity of $p/(p-1)$ gives
\[
h(N)<\prod_{p\in\{7,11,13,17,19,23,29,31\}}\frac{p}{p-1}=\frac{86822723}{49766400}<2 .
\]
The gap $g$ is odd. If $p_1=3$, Lemma~\ref{lem:gapineq} gives $2g<10$, so $g\in\{1,3\}$. If some
$p_i$ with $i\ge 2$ is $1\bmod 3$, then $3\mid\varphi(R)$ and $3\mid g$. Otherwise every $p_i-1$
with $i\ge 2$ is $1\bmod 3$, so $2\varphi(R)=4\prod_{i\ge2}(p_i-1)\equiv 1\pmod 3$ and
$g\equiv -1\equiv 2\pmod 3$. Both exclude $g=1$, so $g=3$. If $p_1=5$, the bound is $2g<12$,
giving $g\in\{1,3,5\}$.
\end{proof}
The case $p_1=3$ is formalized in Lean as \texttt{gap\_three} (Section~\ref{sec:lean}).

\subsection{Prefix cutoffs and the sector decomposition}\label{sec:prefix}
By Proposition~\ref{prop:gapthree}, an odd eight-prime counterexample has $p_1=3$ and gap
$R-2\varphi(R)=3$ (Lemma~\ref{lem:gapineq} gives $2g<3+8-1=10$, parity gives $g\in\{1,3\}$, and
$g=1$ is impossible modulo $3$), or $p_1=5$ and gap $g\in\{1,3,5\}$ (from $2g<5+8-1=12$ and
parity). In both cases $g<B_1$ ($B_1=4$, resp.\ $8$).

\begin{lemma}[prefix envelope]\label{lem:prefix}
Let $N$ be an odd eight-prime counterexample with $p_1\in\{3,5\}$ and gap $g$. Then every proper
prefix has $A_j>0$ and $\gcd(P_j,B_j)\mid g$. If $j<8$ and $r=8-j$ primes remain, the next prime
$v=p_{j+1}$ satisfies
\[
v>p_j,\qquad P_jv^{r}>B_j(v-1)^{r},\qquad v<\frac{rB_j}{A_j},
\]
and, if $j+1<8$, also $vA_j>B_j$.
\end{lemma}
\begin{proof}
If $A_j\le 0$ for some $j<8$, then $A_{j+1}=p_{j+1}A_j-B_j\le -B_j$, and inductively
$A_8\le -B_7<-g$, a contradiction; so $A_j>0$, and $vA_j>B_j$ is $A_{j+1}>0$. The gcd condition was
noted in Section~\ref{sec:prelim}. Since $g>0$,
\[
1<\frac{R}{2\varphi(R)}=\frac{P_j}{B_j}\prod_{i>j}\frac{p_i}{p_i-1}\le\frac{P_j}{B_j}
\Bigl(\frac{v}{v-1}\Bigr)^{r},
\]
because $p/(p-1)$ decreases. Bernoulli's inequality $(1-1/v)^r\ge 1-r/v$ then gives
$P_j>B_j(1-r/v)$, that is $vA_j<rB_j$.
\end{proof}

\begin{lemma}\label{cor:p2}
If $p_1=3$ then $p_2<28$. If $(p_1,p_2)=(3,5)$ then $17\le p_3<96$ and $p_3\not\equiv 1\pmod 5$,
so
\[
p_3\in\{17,19,23,29,37,43,47,53,59,67,73,79,83,89\}.
\]
\end{lemma}
\begin{proof}
For the prefix $(3)$, $(P_1,B_1,A_1)=(3,4,1)$ and $r=7$, so $p_2<28$. For $(3,5)$,
$(P_2,B_2,A_2)=(15,16,1)$ and $r=6$, so $p_3<96$. If $p_3\equiv 1\pmod 5$ then
$5\mid\gcd(P_3,B_3)$, which does not divide $3$. For $p_3=7,11,13$ one has
$A_3=-9,-5,-3$, contradicting $A_3>0$.
\end{proof}

\begin{lemma}[two-prime tail]\label{lem:twotail}
Fix the first six primes of a support of gap $g$, with $P=P_6$, $B=B_6$, $A=A_6>0$. The last two
primes $x<q$ satisfy
\[
(Ax-B)(Aq-B)=BP-Ag,
\]
with both factors positive. Hence they are determined by a divisor pair of $BP-Ag$.
\end{lemma}
\begin{proof}
Expanding $Pxq-B(x-1)(q-1)=g$ gives $g=-Axq+B(x+q)-B$; multiply by $-A$ and complete the product.
The factor $Ax-B=A_7$ is positive by Lemma~\ref{lem:prefix}, and then so is $Aq-B$.
\end{proof}

\medskip\noindent\emph{The sector decomposition.} An odd eight-prime counterexample therefore
lies in one of the following sectors, indexed by its first primes; Section~\ref{sec:ledger} records
how each is closed.
\begin{enumerate}
\item $p_1=5$ ($g\in\{1,3,5\}$), and $p_1=3$ with $7\le p_2<28$ ($g=3$): the exact enumeration of
Section~\ref{sec:certs-other}, which walks the tree of Lemma~\ref{lem:prefix} down to six-prime
prefixes and applies Lemma~\ref{lem:twotail}.
\item $(p_1,p_2)=(3,5)$, with $p_3$ as in Lemma~\ref{cor:p2}. For $p_3=19$ the envelope gives
$97\le p_4<478$, with $48$ values surviving the gcd test; for $p_3=17$ it gives
$257\le p_4<1278$, with $106$ values surviving (Section~\ref{sec:lean}).
\item Within $(3,5,17)$, the branch $p_4=257$, and inside it the Fermat prefix
$(3,5,17,257,65537)$ (Section~\ref{sec:fermat} and Section~\ref{sec:residual}).
\end{enumerate}
At a five-prime prefix the three remaining primes are treated by the methods of
Sections~\ref{sec:boxes}--\ref{sec:wheel}, or by the divisor parametrisation of
Lemma~\ref{lem:div}.

\subsection{Rational boxes, integer strips and localized bands}\label{sec:boxes}
Fix an admissible five-prime prefix $(P,B,A)$ with $A>0$ and gap three. For the sixth prime $X$
put
\[
\begin{gathered}
a=AX-B,\qquad \beta=B(X-1),\qquad F=\beta^2-a(\beta+3)=\beta PX-3a,\\
\delta=\beta/a,\qquad K=F/a^2=\delta^2-\delta-3/a .
\end{gathered}
\]
(For the prefix $(3,5,17,257,q)$, $a$ is the $a$ of Lemma~\ref{lem:sym}.) Expanding
\eqref{eq:gaptail} gives
\begin{equation}\label{eq:hyp}
aYZ-\beta(Y+Z)+\beta+3=0,\qquad (aY-\beta)(aZ-\beta)=F,\qquad
Z=\frac{\beta(Y-1)-3}{aY-\beta}.
\end{equation}
By Lemma~\ref{lem:prefix}, $a>0$ and $B/A<X<3B/A$; the seven-prime prefix gives $Y>\delta$.
Put $t=(aY-\beta)/\beta=(Y-\delta)/\delta$. Then $t\ge 1/\beta$ by integrality, $t^2<K/\delta^2<1$
since $Z>Y$, and
\begin{equation}\label{eq:param}
Y=\delta(1+t),\qquad Z=\delta+\frac{K}{\delta t},\qquad YZ=\delta^2+K+\delta^2t+\frac{K}{t}.
\end{equation}
These identities are exact; a box in $(X,t)$ contains non-integer points as well, so the
certificates below are relaxations and never assume primality.

\medskip\noindent\emph{Prefix part of the deletion bound.} For $r>0$ and a prefix prime $p$ let
$E_p(r)=\min\{e\ge2:p^e\ge2r\}$, the least admissible value of $a_p+1$, and
$v_p(r)=r/p^{E_p(r)}$. Put
\[
W(r)=\sum_{p\mid P}v_p(r)+\min_{p\mid P}(p-1)v_p(r).
\]
Applying Lemma~\ref{lem:deletion} at the five prefix primes and replacing actual exponents by
minimal ones shows that a counterexample satisfies $W(R)+\tau_X+\tau_Y+\tau_Z>3$. Between the
breakpoints $p^e/2$ every term of $W$ is linear and increasing in $r$, and at a breakpoint the
smaller exponent still applies; so the maximum of $W$ on an interval $[r_-,r_+]$ is attained at
$r_+$ or at a breakpoint inside it, and is computed from a finite list.

\begin{proposition}[rational box certificate]\label{prop:box}
Fix an integer interval $X_0\le X\le X_1$ with $X_0>B/A$ and a box $t\in[u,v]$,
$0<u\le v\le 1$. Write $\delta_0,K_0$ and $\delta_1,K_1$ for the values at $X_0$ and $X_1$, and
\[
Y_-=\delta_1(1+u),\quad Y_+=\delta_0(1+v),\quad
Z_-=\delta_1+\frac{K_1}{\delta_1v},\quad Z_+=\delta_0+\frac{K_0}{\delta_0u}.
\]
If $Y_+\le X_0$ or $Z_+\le Y_-$ the box is empty; otherwise replace $Y_-$ by $\max(Y_-,X_0)$ and
$Z_-$ by $\max(Z_-,Y_-)$. Put
\[
\Pi_+=\delta_0^2+K_0+\max\Bigl(\delta_0^2u+\frac{K_0}{u},\,\delta_0^2v+\frac{K_0}{v}\Bigr),\qquad
\Pi_-=\delta_1^2+K_1+L,
\]
where $L=\delta_1^2v+K_1/v$ if $\delta_1^2v^2\le K_1$ and $L=2K_1$ otherwise, and
$r_-=PX_0\max(Y_-Z_-,\Pi_-)$, $r_+=PX_1\min(Y_+Z_+,\Pi_+)$. Let $W_*=\max_{[r_-,r_+]}W$, let
$f_p=\min\{e\ge2:H_p^e\ge 2r_-\}$ with $H_X=X_1$, $H_Y=Y_+$, $H_Z=Z_+$, and
\[
\begin{aligned}
C_X&=\min\bigl(\tfrac12,\ r_+/X_0^{f_X},\ P\Pi_+/X_0^{f_X-1}\bigr),\\
C_Y&=\min\bigl(\tfrac12,\ r_+/Y_-^{f_Y},\ PX_1Z_+/Y_-^{f_Y-1}\bigr),\\
C_Z&=\min\bigl(\tfrac12,\ r_+/Z_-^{f_Z},\ PX_1Y_+/Z_-^{f_Z-1}\bigr).
\end{aligned}
\]
If $r_->r_+$, or $W_*+C_X+C_Y+C_Z\le 3$, no counterexample has $X\in[X_0,X_1]$ and $t\in[u,v]$.
A finite cover of $t\in[1/(B(X_1-1)),1]$ by such boxes excludes the whole interval.
\end{proposition}
\begin{proof}[Sketch]
On this range $\delta$, $K$ and $K/\delta$ decrease in $X$: $\delta'=-BP/a^2$,
$K'=[-BP(2\delta-1)+3A]/a^2<0$ and $(K/\delta)'=-BP/a^2+3/[B(X-1)^2]<0$. This gives the
coordinate bounds. Convexity of \eqref{eq:param} in $t$ gives $YZ\le\Pi_+$, and AM--GM with
$K_1<\delta_1^2$ gives $YZ\ge\Pi_-$; so $r_-\le R\le r_+$. The exponent bounds $f_p$ follow from
$p^{a_p+1}\ge2R$, and $C_X,C_Y,C_Z$ bound $\tau_X,\tau_Y,\tau_Z$ (using $\tau_X=PYZ/X^{a_X}$
and similarly for $Y,Z$). The final inequality contradicts the consequence of
Lemma~\ref{lem:deletion} stated above.
\end{proof}
A failed box is not an exclusion: it is subdivided or retained. All comparisons are in exact
rational arithmetic.

\medskip\noindent\emph{Rectangles.} In sector~17 the same idea is applied in the variables $X$
and the integer offset $j=Y-\lfloor\delta\rfloor$. For a real base $\xi>1$ and $r>0$ write
$E(\xi,r)=\min\{e\ge2:\xi^e\ge2r\}$, so that $E_p(r)=E(p,r)$.

\begin{proposition}[rectangle certificate]\label{prop:rect}
Let the prefix be $(3,5,17,353,929)$, so $P=83{,}623{,}935$, $B=P+1$, $A=1$ and $a=X-B$, and
put $w=Y-\delta$. An ordered tail has $0<w<\sqrt K$ and
\[
Y=\delta+w,\qquad Z=\delta+\frac{K}{w},\qquad R=PX\Bigl(\delta^2+K+\delta\bigl(w+\tfrac{K}{w}\bigr)\Bigr),
\]
and $j=Y-\lfloor\delta\rfloor\ge1$ satisfies $j-1<w\le j$. Fix $X_0\le X\le X_1$ with $X_0>B$
and $J_0\le j\le J_1$ with $J_0\ge2$. Put $\delta_-=\delta(X_1)$, $\delta_+=\delta(X_0)$,
$K_-=K(X_1)$, $K_+=K(X_0)$, $u=J_0-1$ and $v=J_1$. If $u^2\ge K_+$ there is no ordered tail in the
rectangle. Otherwise let
\[
\begin{aligned}
Y_-&=\delta_-+u, & Y_+&=\min(\delta_++v,\,2\delta_+),\\
Z_-&=\delta_-+K_-/v, & Z_+&=\delta_++K_+/u,
\end{aligned}
\]
\[
\begin{aligned}
L&=PX_0\Bigl[\delta_-^2+K_-+\delta_-\max\bigl(u+K_-/v,\ 2\lfloor\sqrt{K_-}\rfloor\bigr)\Bigr],\\
H&=PX_1\Bigl[\delta_+^2+K_++\delta_+\max\bigl(u+K_+/u,\ v+K_+/v\bigr)\Bigr].
\end{aligned}
\]
Put $e_X=E(X_1,L)$, let $e_Y$ be the least integer with $e_Y\ge E(Y_+,L)$ and
$Y_+^{e_Y-1}\ge2PX_0Z_-$, and let $e_Z$ be the least integer with $e_Z\ge E(Z_+,L)$ and
$Z_+^{e_Z-1}\ge2PX_0Y_-$. Let $W^*$ be the maximum of $W$ at $H$ and at all $p^e/2\in[L,H]$
with $p\mid P$ and $e\ge2$. If
\begin{equation}\label{eq:rect}
W^*+\min\Bigl(\frac12,\frac{H}{X_0^{e_X}}\Bigr)+\min\Bigl(\frac12,\frac{PX_1Z_+}{Y_-^{e_Y-1}}\Bigr)
+\min\Bigl(\frac12,\frac{PX_1Y_+}{Z_-^{e_Z-1}}\Bigr)\le 3,
\end{equation}
no counterexample has $(X,j)$ in the rectangle.
\end{proposition}
\begin{proof}
For $X>B$ one has $\delta'=-B(B-1)/(X-B)^2<0$ and
$K'=\bigl((2\delta-1)(-B(B-1))+3\bigr)/(X-B)^2<0$, and $K<\delta^2$. The ordering $Y<Z$ gives
$w^2<K$, hence the first exclusion, and monotonicity gives the coordinate bounds, including
$Y<2\delta$. The function $w+K_+/w$ is convex for $w>0$, so its maximum on $[u,v]$ is at an
endpoint; the lower bound with $K_-$ follows from AM--GM and $u\le w\le v$. Thus $L\le R\le H$.
The conditions $p^{a_p+1}\ge 2R$, together with $Y^{a_Y}\ge 2PXZ$ and $Z^{a_Z}\ge 2PXY$ (that is,
$\tau_Y,\tau_Z\le\frac12$), show that $a_X+1\ge e_X$, $a_Y+1\ge e_Y$ and $a_Z+1\ge e_Z$, so the three
capped terms bound $\tau_X$, $\tau_Y$, $\tau_Z$. Applying Lemma~\ref{lem:deletion} at the five
prefix primes and taking the minimum of the five bounds, as for $W$ above, shows that a
counterexample makes the left side of \eqref{eq:rect} exceed $3$. Every quantity in
\eqref{eq:rect} is rational (the floor uses an integer square root), and no floating-point
comparison is used.
\end{proof}
For each slab $[X_0,X_1]$ the offsets $1\le j\le\lfloor\sqrt{K(X_0)}\rfloor+2$ are partitioned
into rectangles certified by Proposition~\ref{prop:rect} and retained intervals; this covers all
ordered tails. The case $j=1$ is always retained, and retained intervals are tested exactly
(Lemma~\ref{lem:halfsum} or exact division).

\medskip\noindent\emph{Outward-rounded integer form.} For a fixed sixth prime $X$ of a prefix
$(3,5,17,p_4,p_5)$ with $F>0$, the ordered values of $Y$ lie in
\[
Y_{\mathrm{lo}}=\max\bigl(X+1,\lfloor\beta/a\rfloor+1\bigr)\le Y\le
Y_{\mathrm{hi}}=\Bigl\lfloor\frac{\beta+\lfloor\sqrt{F-1}\rfloor}{a}\Bigr\rfloor,
\]
the upper bound coming from $(aY-\beta)^2<F$; if $F\le0$ there is no tail. Put
$Z(Y)=(\beta(Y-1)-3)/(aY-\beta)$ and $R(Y)=PXYZ(Y)$; both decrease on the ordered branch. For an
interval $I=[y_0,y_1]$ of $Y$ put $R_-=R(y_1)$, $R_+=R(y_0)$, let $W^*$ be the maximum of $W$ at
$R_+$ and at the thresholds $p^e/2\in[R_-,R_+]$, and
\[
\begin{gathered}
e_X=E(X,R_-),\quad m=\min\{i\ge1:y_1^{\,i}\ge2PXZ(y_1)\},\quad
n=\min\{i\ge1:Z(y_0)^i\ge2PXy_0\},\\
C_X=\min\Bigl(\frac12,\frac{R_+}{X^{e_X}}\Bigr),\quad
C_Y=\min\Bigl(\frac12,\frac{PXZ(y_0)}{y_0^{\,m}}\Bigr),\quad
C_Z=\min\Bigl(\frac12,\frac{PXy_1}{Z(y_1)^n}\Bigr),
\end{gathered}
\]
so that $a_Y\ge m$ and $a_Z\ge n$ on $I$. As above, a counterexample with $Y\in I$ requires
$3<V(I):=W^*+C_X+C_Y+C_Z$.

\begin{proposition}[integer interval certificate]\label{prop:intcert}
Let $S=2^{40}$ and, for a rational $t\ge0$, $\rho_S(t)=\lceil St\rceil$. Let $W_S(r)$ be obtained
from $W(r)$ by rounding each of the five summands and each of the five candidates for the minimum
with $\rho_S$, let $W_S^*$ be its maximum over the same endpoint and threshold list, and put
$U(I)=W_S^*+\rho_S(C_X)+\rho_S(C_Y)+\rho_S(C_Z)$. Then
\[
V(I)\le U(I)/S<V(I)+9/S .
\]
Hence $U(I)\le 3S$ excludes every counterexample with $Y\in I$.
\end{proposition}
\begin{proof}
$0\le\rho_S(t)/S-t<1/S$, and taking minima and maxima preserves a one-sided error bound, so
$W_S^*/S-W^*\in[0,6/S)$; the three tail terms add less than $3/S$. Since $S$ is even, the cap
$\frac12$ is represented exactly by $S/2$. All thresholds are decided by integer cross-products,
for example $n$ by comparing $N^n$ with $2PXy_0D^n$ when $Z(y_0)=N/D$.
\end{proof}
In the verifier, the complement of the retained bands in $[Y_{\mathrm{lo}},Y_{\mathrm{hi}}]$ is
checked recursively: an interval succeeds if $U(I)\le3S$; otherwise it is bisected, and a failure on
a single point rejects the proposed certificate. A timeout, overflow or failed check is never
counted as an exclusion.

Near the pole $Y=\delta$ the relaxation keeps points arbitrarily close to $t=0$ where no integer
solution exists. The next two results replace that part of the box cover by integer checks.

\begin{proposition}[integer strips]\label{prop:strip}
Fix $X_0\le X\le X_1$ and an integer $J\ge 1$. Suppose that boxes as in
Proposition~\ref{prop:box} exclude all points with
$t\ge\max\{1/(B(X_1-1)),\,J/\delta(X_0)\}$, and that for every admissible prime $X$ in the
interval, the odd integers $Y=\lfloor\delta(X)\rfloor+j$ with $1\le j\le J$ and $Y>X$ give no
ordered prime pair through \eqref{eq:hyp}. Then the interval contains no counterexample.
\end{proposition}
\begin{proof}
Since $\delta$ decreases, $\delta(X)\le\delta(X_0)$. If $Y-\delta(X)\ge J$ then
$t\ge J/\delta(X_0)$ and the boxes apply. Otherwise $0<Y-\delta(X)<J$, and integrality forces
$Y=\lfloor\delta(X)\rfloor+j$ with $1\le j\le J$; then $Z$ is forced by \eqref{eq:hyp}. Testing
all odd such $Y$ is a relaxation of testing primes.
\end{proof}

\begin{proposition}[localized bands]\label{prop:band}
Let $S\ge1$ and let $[U_k/S,V_k/S]$, $0\le U_k\le V_k\le S$, be finitely many bands whose
complement in $[1/(B(X_1-1)),1]$ is covered by boxes as in Proposition~\ref{prop:box}. Then it
suffices, for each admissible prime $X$, to check the odd $Y>\max(X,\delta(X))$ with
\[
\Bigl\lceil\frac{\beta(S+U_k)}{aS}\Bigr\rceil\le Y\le\Bigl\lfloor\frac{\beta(S+V_k)}{aS}\Bigr\rfloor .
\]
\end{proposition}
\begin{proof}
For fixed $X$, $t=(aY-\beta)/\beta$ is increasing in $Y$; intersecting each band with the
integers gives the displayed range. In the implementation failed boxes are rounded outward to
bands with $S=2^{60}$, which can only enlarge the search.
\end{proof}

\medskip\noindent\emph{Use in the proof.} Combined with exact divisor enumeration of $F$ on the
remaining candidates, these certificates closed the branch $(3,5,19,97)$
(Section~\ref{sec:certs-19}) and, in sector~17, the branches $337$ and $379$ and the residuals of
branch $353$ (Section~\ref{sec:certs-17}). These branches are also verified in Lean
(Section~\ref{sec:lean}); the computations are independent of it.

\subsection{The modular wheel}\label{sec:wheel}
Keep the notation of Section~\ref{sec:boxes}. On a retained strip or band the remaining test is
whether $aY-\beta$ divides $\beta(Y-1)-3$. Most candidates $Y$ are removed first by a local test.
For a prime $q$ below $Y$ and $Z$, let $F_q=\{0,1\}$ if $q$ is a prefix prime other than $3$, and
$F_q=\{0\}$ otherwise. A prime $Y$ or $Z$ is never $0\bmod q$; and if $q\mid P$, $q\ne 3$, then
reducing \eqref{eq:gaptail} modulo $q$ gives $B(X-1)(Y-1)(Z-1)\equiv-3\not\equiv0$, so neither is
$1\bmod q$.

\begin{lemma}[exact local mask]\label{lem:mask}
Let $Y\notin F_q$ modulo $q$, and put $d_q=aY-\beta$ and $n_q=\beta(Y-1)-3$ in $\mathbb F_q$. There
is a residue $Z\notin F_q$ with $d_qZ=n_q$ if and only if either $d_q=n_q=0$, or $d_q\ne0$,
$n_q\ne0$ and, when $1\in F_q$, also $n_q\ne d_q$.
\end{lemma}
\begin{proof}
If $d_q=0$ a solution exists if and only if $n_q=0$, and then any allowed residue works.
Otherwise the unique solution is $n_q/d_q$, and excluding $0$ and, where required, $1$ gives the
stated conditions.
\end{proof}
The test is necessary, not sufficient, and the singular case $d_q=n_q=0$ is retained. The
\emph{modular wheel} intersects the allowed classes of $Y$ for $q=3,5,7,11$ with the odd residues
modulo $2310$ (or for $q=3,5,7$ modulo $210$), traverses only those progressions, and applies the
remaining small primes and the large prefix primes before the exact division. For the prefix
$(3,5,19,103,1399)$, where $B-P=3$, the equation is first divided by $3$ (with $a=X-B/3$,
$\beta=(B/3)(X-1)$, it becomes $(aY-\beta)Z=\beta(Y-1)-1$).

\medskip\noindent\emph{Use in the proof.} The wheel closed the $15$ residual intervals of the
prefix $(3,5,19,103,1399)$, and it reproduces the strip scans of the branch $(3,5,19,97)$ with far
fewer divisions (Section~\ref{sec:certs-19}).

\begin{remark}[near-pole sieve]\label{rem:nearpole}
For the Fermat prefix, in the notation of Lemmas~\ref{lem:sym} and~\ref{lem:div} with $d=1$, one
has $\Delta=aY-\beta$ and $K=F$. For every prime solution and each $p\in\{5,17,257,65537\}$,
$\Delta\not\equiv0,3$ and $a\not\equiv0,-1\pmod p$: here $p\mid M$ and $B_5\equiv1\pmod p$, so
Lemma~\ref{lem:sym} gives $abc\equiv-3$ and $\Delta c\equiv-3$, while $a,b,c\not\equiv-1$ because
$X,Y,Z$ are primes larger than $p$. Tabulating the admissible pairs $(\Delta,a)\bmod q$ for small
primes $q$ gives a sieve with which the second author excluded every prime solution with
$1\le a\le 95{,}414{,}201$ and $1\le\Delta\le 2^{28}-1$. That auxiliary exclusion was an input only
to earlier partial treatments of the Fermat prefix, which are superseded by
Section~\ref{sec:residual}; it is not used in the proof.
\end{remark}

\subsection{\texorpdfstring{The Fermat prefix $3,5,17,257,65537$}{The Fermat prefix 3, 5, 17, 257, 65537}}\label{sec:fermat}
For the Fermat prefix, $P=P_5=2^{32}-1$, $B=B_5=2^{32}$ and $A=1$, so
$a=X-2^{32}$, $\beta=2^{32}(X-1)$, and \eqref{eq:gaptail} reads
$(2^{32}-1)XYZ-2^{32}(X-1)(Y-1)(Z-1)=3$, equivalently
\[
XYZ+3=2^{32}\bigl(XY+XZ+YZ-X-Y-Z+1\bigr).
\]
By Lemma~\ref{lem:prefix}, $2^{32}<X<3\cdot2^{32}$.

\begin{remark}[the original Fermat tail bound]\label{rem:fermattail}
An earlier analytic argument of the second author excludes $X\ge c\cdot2^{32}$ with
$c=2439/1000$. With $B=2^{32}$ and $X\ge cB$, the equation gives $1/B<1/X+1/Y+1/Z<1/B+1/B^2$, whence
$26B^4<R<UB^4$ with $U=c^3/(c-2)$; this forces $a_p+1\ge 85,58,33,17,9$ for
$p=3,5,17,257,65537$ and $\tau_Z<1/3$, and the exact inequality
\[
UB^4\Bigl(\frac{3}{3^{85}}+\frac{1}{5^{58}}+\frac{1}{17^{33}}+\frac{1}{257^{17}}+
\frac{1}{65537^{9}}\Bigr)+\frac43<3
\]
(left side about $2.9975$) contradicts Lemma~\ref{lem:deletion} with $j=1$. It is the analytic
prototype of \texttt{fermat\_two\_B} (Section~\ref{sec:lean2B}), which excludes $X>2^{33}$ and
supersedes it; it is not used in the proof.
\end{remark}

\medskip\noindent\emph{The half-sum quadratic.} Let $g=\gcd(a,\beta)$; for $X$ prime,
$a$ is odd and $g=\gcd(a,2^{32}-1)\in\{1,3\}$. Put $a'=a/g$, $\beta'=\beta/g$, $\gamma=3/g$, so
$a'$ is odd, $\gcd(a',2\beta')=1$, and \eqref{eq:hyp} becomes
\begin{equation}\label{eq:norm}
a'YZ-\beta'(Y+Z)+\beta'+\gamma=0 .
\end{equation}
Since $Y,Z$ are odd, put $s=(Y+Z)/2$ and $r=(Z-Y)/2$. Then \eqref{eq:norm} is
$a'(s^2-r^2)=2\beta's-\beta'-\gamma$, so
\[
s\equiv s_0=(\beta'+\gamma)(2\beta')^{-1}\pmod{a'},\qquad 0\le s_0<a' .
\]
Writing $s=s_0+a'k$ and $p_0=(2\beta's_0-\beta'-\gamma)/a'\in\mathbb Z$, one has $YZ=p_0+2\beta'k$
and
\begin{equation}\label{eq:halfsum}
Q_a(k)=(s_0+a'k)^2-p_0-2\beta'k=r^2 .
\end{equation}

\begin{lemma}[half-sum test]\label{lem:halfsum}
Let $[L,H]$ be an integer range of $Y$ on the ordered branch. Every ordered prime pair with
$Y\in[L,H]$ gives an integer $k$ with
\[
\Bigl\lceil\frac{\lceil (H+Z(H))/2\rceil-s_0}{a'}\Bigr\rceil\le k\le
\Bigl\lfloor\frac{\lfloor (L+Z(L))/2\rfloor-s_0}{a'}\Bigr\rfloor
\]
for which $Q_a(k)$ is a square; conversely a square $Q_a(k)=r^2$ gives an integer solution
$Y=s-r$, $Z=s+r$ of \eqref{eq:norm}, which must still be tested for range, parity and primality.
\end{lemma}
\begin{proof}
On the ordered branch $Z(Y)=(\beta(Y-1)-3)/(aY-\beta)$ satisfies $Z'(Y)=-F/(aY-\beta)^2<-1$, so
$s$ decreases in $Y$; this gives the range of $k$. The converse is substitution.
\end{proof}
No factorization of $F$ is needed. The same reduction holds for any five-prime prefix with
gap three (with $a=AX-B$ and $g=\gcd(a,\beta)\in\{1,3\}$); it was used in sector~17.

\medskip\noindent\emph{Local solvability.} Let $J_q=\{0,1\}$ for $q\in\{5,17,257,65537\}$ and
$J_q=\{0\}$ otherwise; a tail prime $Y$ or $Z$ larger than $q$ lies outside $J_q$ modulo $q$.

\begin{theorem}[nonsingular local points]\label{thm:local}
For every admissible $a$ and every prime $q$, \eqref{eq:norm} has a solution modulo $q$ with
$Y,Z\notin J_q$ and at least one of $a'Y-\beta'$, $a'Z-\beta'$ nonzero modulo $q$. It lifts to
solutions modulo every power of $q$ with the same restrictions.
\end{theorem}
\begin{proof}[Sketch]
$q=2$: $a',\gamma$ are odd and $\beta'$ is even; take $Y=Z=1$. $q=3$: if $g=1$, then
$a\equiv a'\equiv\beta'\equiv1$ and $\gamma\equiv0$, and $(1,2)$ works; if $g=3$, then
$\beta'\equiv a'+1$ and $\gamma=1$, and $(1,1)$ works. For a prefix prime $q>3$, $q\nmid a'$
and $\beta'\equiv a'$, so the equation is $(Y-1)(Z-1)=-\gamma/a'\ne0$, solvable with
$Y-1,Z-1\in\{1,\dots,q-2\}$ (at $q=5$ the products of $1,2,3$ cover all nonzero residues). For
$q>5$ not in the prefix: if $q\mid a'$ the equation is a line with at least $q-2$ admissible
points; if $q\nmid a'F'$, where $F'=F/g^2$, the substitution $(U,V)=(a'Y-\beta',a'Z-\beta')$
gives the hyperbola $UV=F'$ with $q-1$ points, of which at least $q-1-2|J_q|>0$ are admissible;
if $q\nmid a'$ and $q\mid F'$, take $Y=\beta'/a'$ and any $Z\ne0,\beta'/a'$. In every case one
partial derivative is a unit, and Hensel's lemma in one coordinate lifts the point.
\end{proof}

\begin{lemma}[no fixed-modulus obstruction]\label{cor:local}
For every admissible $a$ and every modulus $m\ge1$ there are residues $k,r$ modulo $m$ satisfying
\eqref{eq:halfsum} modulo $m$, with $s_0+a'k\pm r$ outside $J_q$ for every prime $q\mid m$.
\end{lemma}
\begin{proof}[Sketch]
For an odd prime power $q^e\| m$ with $j=v_q(a')$, lift a point of Theorem~\ref{thm:local} to
modulus $q^{e+j}$; reducing \eqref{eq:norm} modulo $q^j$ gives $s\equiv s_0\pmod{q^j}$, so
$s\equiv s_0+a'k$ for some $k$, and dividing by $a'$ gives \eqref{eq:halfsum} modulo $q^e$. At
$q=2$ lift to $2^{e+1}$ with odd representatives. Combine by the Chinese remainder theorem.
\end{proof}
In the nondegenerate case $q\nmid a'F'$ the number of admissible half-sum residues modulo $q$ is
at least $\lceil(q-1-2|J_q|)/2\rceil$, so adding finitely many moduli never removes every class.
Thus no purely congruential argument closes \eqref{eq:halfsum}: congruences can empty a
sufficiently short interval of $k$, but not all of them. Together with the feasible
real-relaxation point of Section~\ref{sec:residual}, which defeats every argument by real boxes and
bands, this explains why the range $2^{32}<X<2^{33}$ is closed by exhaustive integer computation
(Section~\ref{sec:residual}) rather than by the methods of this section.

\section{Seven prime factors}
\begin{proof}[Proof of Theorem~\ref{thm:seven}]
The even case is Zelinsky's Proposition~6. For odd $N$ with $k\le 7$ prime factors, both proofs
start from the gap inequality (Lemma~\ref{lem:gapineq}): a counterexample satisfies
$0<2g<p_1+k-1$, where $p_1$ is the smallest prime factor and $g=R-2\varphi(R)$. For a seven-prime
support with five-prime prefix of product $P$, $B=2\varphi(P)$ and $A=B-P$, the last two primes
$x<q$ then satisfy, by the computation in the proof of Lemma~\ref{lem:twotail},
\[
(Ax-B)(Aq-B)=BP-Ag,
\]
so they are determined by a divisor pair of $BP-Ag$.

The exhaustive search over the resulting finite tree leaves exactly one odd seven-prime support,
\[
(3,5,17,353,929,104{,}499{,}937,418{,}600{,}093).
\]
On it the condition $p^{a+1}\ge 2R$ forces the exponents to be at least $(52,35,20,9,8,3,2)$, and
with $M$ the corresponding product, $M/3$ is a non-deficient proper divisor of every admissible
$N$. So no counterexample exists.

The second author's proof is an exhaustive integer enumeration~\cite{NewtonSeven}. The first
author's proof is in Lean (\texttt{Zelinsky.four\_prime\_case} through
\texttt{Zelinsky.seven\_prime\_case}; Section~\ref{sec:lean}). The two were developed separately
and find the same sole support with the same minimum exponent vector.
\end{proof}

\section{Eight prime factors}
Let $N$ be odd with eight prime factors and every component at least $2R$. The sectors are
closed as follows; the ledger in Section~\ref{sec:ledger} gives references and status for each.
\begin{enumerate}
\item If $p_1\ge 7$ the abundancy product is below $2$. If $p_1=5$, or $p_1=3$ and $p_2\ge 7$ (so
$7\le p_2<28$ by the prefix cutoffs), a combined exact search over $15{,}960$ six-prime prefixes
closes every case (Section~\ref{sec:certs}).
\item Let $p_1=3$, $p_2=5$. Gap three gives $R-2\varphi(R)=3$. The prefix-deficit argument of
Section~\ref{sec:ledger} excludes $p_3\in\{7,11,13\}$, so $p_3\ge 17$.
\item The sectors $p_3\ge 19$ are closed by certificates (computationally and in Lean): $p_3=19$
by the packed certificates of Section~\ref{sec:lean}, and $p_3\ge 23$ by the original format.
\item In sector $p_3=17$ the fourth prime satisfies $257\le p_4<1278$. Every branch except
$p_4=257$ is closed in Lean; this includes the exceptional gap-three support of branch $353$,
which is excluded by exponents (Section~\ref{sec:lean17}).
\item The branch $p_4=257$ is closed in Section~\ref{sec:residual}: the Fermat prefix
$p_5=65537$ by \texttt{fermat\_two\_B} (Lean, $p_6>2^{33}$) and an exhaustive computation
($2^{32}<p_6<2^{33}$), and every other $p_5$ by a pruned computation.
\end{enumerate}

\medskip\noindent\emph{Where each step is computed and checked.}
\begin{itemize}
\item Step~(1): the exact enumeration and its independent replay are described in
Section~\ref{sec:certs-other}; the bound for $p_1\ge7$ is the rational product in the proof of
Proposition~\ref{prop:gapthree}.
\item Step~(2): the three deficits $A_3=-9,-5,-3$ (Lemma~\ref{cor:p2} and
Section~\ref{sec:ledger}); in Lean, \texttt{eight\_third\_lt\_17}.
\item Step~(3): the Lean certificates of Section~\ref{sec:lean} (\texttt{eight\_nineteen},
\texttt{eight\_third\_ge\_23}, \texttt{eight\_third\_ge\_19}); the independent computations for
sector~19 are summarised in Section~\ref{sec:certs-19}.
\item Step~(4): the Lean proof of Section~\ref{sec:lean17}; the computational closures of the
sector-17 branches and their replays are summarised in Section~\ref{sec:certs-17}.
\item Step~(5): \texttt{fermat\_two\_B} (Section~\ref{sec:lean2B}); the exhaustive Fermat
computation (Sections~\ref{sec:certs-fermat} and~\ref{sec:residual}); the pruned computation for
the other fifth primes (Section~\ref{sec:residual}).
\end{itemize}

\section{Computational certificates}\label{sec:certs}
This section records the computations behind the sectors that are closed computationally, with
their run statistics. Common rules apply throughout. Every exclusion is decided in exact integer or
rational arithmetic; no floating-point comparison is used for an exclusion, and a timeout,
overflow or failed check is never counted as one. Scanners report every pair that survives the
necessary tests, composite or not, and each reported pair is resolved by an explicit factor.
Fixed-width fast paths are accompanied by an audit bounding their intermediates (below the signed
$128$-bit limit), and independent replays use arbitrary-precision integers. A public archive of
the scripts, certificates and recorded outputs described here accompanies the paper as
supplementary material~\cite{Zenodo}; the second author's delivery archives each carry a SHA-256 manifest, and
the Lean source is public (Section~\ref{sec:lean}).

\subsection{Prefixes other than \texorpdfstring{$(3,5)$}{(3,5)}}\label{sec:certs-other}
The sectors $p_1=5$, and $p_1=3$ with $7\le p_2<28$, are closed by an exact enumeration of the
second author (2 December 2026), replayed independently by the first author. The verifier walks
the tree of prefixes, cut off from above by the prefix inequality $P\,p^{r}>B\,(p-1)^{r}$ for the
$r$ primes still to be chosen. For each six-prime prefix it takes every value $D=R-2\varphi(R)$
permitted by Section~\ref{sec:analytic} ($D=3$ if $p_1=3$; $D\in\{1,3,5\}$ if $p_1=5$) with
$\gcd(P,B)\mid D$, and finds the last two primes $x<q$ from
\[
(Ax-B)(Aq-B)=BP-AD,\qquad A=B-P.
\]
When the admissible interval for $x$ has more than $500$ integers, it factors $C=BP-AD$ and runs
over the divisors $u<\sqrt C$ with $u\equiv -B\pmod A$; otherwise it enumerates the primes $x$ in the
interval directly. Every factorization is checked by multiplying it out, and every primality claim
is decided by the Miller--Rabin test to the first twelve prime bases, which is deterministic below
$318{,}665{,}857{,}834{,}031{,}151{,}167{,}461$~\cite{SW}; the verifier asserts that each argument is
below this bound. Every candidate is checked against the gap identity exactly.

The run visits $15{,}960$ six-prime prefixes, checks $8{,}005$ factorizations, and returns an empty
list of supports in both sectors. The largest primality-test argument is
$52{,}800{,}316{,}112{,}483{,}997{,}229$. The case $(p_1,p_2)=(3,5)$ is not part of this search; it is
covered by the remaining sections and the ledger. The verifier is part of the supplementary
material.

\subsection{\texorpdfstring{Sector $3,5,19$}{Sector 3, 5, 19}}\label{sec:certs-19}
The whole sector is verified in Lean (Section~\ref{sec:lean}); the computations below are
independent of that proof.

\medskip\noindent\emph{The branch $(3,5,19,97)$.} After the earlier small-branch computations,
$61{,}993{,}108$ integer sixth-prime positions in $1{,}189$ fifth-prime branches were outstanding.
Strips and localized bands (Propositions~\ref{prop:strip} and~\ref{prop:band}) removed the
following pairwise disjoint sets of positions.
\begin{center}\small
\begin{tabular}{lrrr}\toprule
Pass & New positions & Sixth-prime candidates & Divisibility checks\\\midrule
$J=128$, large intervals & 23{,}307{,}737 & 1{,}101{,}435 & 66{,}323{,}060\\
$J=128$, next intervals & 19{,}270{,}532 & 1{,}166{,}082 & 59{,}471{,}745\\
$J=128$, other intervals & 10{,}708{,}453 & 719{,}753 & 41{,}858{,}516\\
$J=512$ & 692{,}322 & 35{,}048 & 8{,}959{,}840\\
$J=2048$ & 4{,}795{,}661 & 280{,}591 & 276{,}970{,}839\\
$J=16384$ & 1{,}680{,}533 & 96{,}339 & 674{,}712{,}508\\
Localized bands & 688{,}921 & 38{,}836 & 946{,}196{,}073\\\midrule
Total & 61{,}144{,}159 & 3{,}438{,}084 & 2{,}074{,}492{,}581\\\bottomrule
\end{tabular}
\end{center}
The remaining $848{,}949$ positions, in $1{,}256$ residual intervals, contain $42{,}183$
admissible sixth primes. Each was closed by complete divisor-pair enumeration: with
$g=\gcd(a,\beta)\in\{1,3\}$, the integer $F/g^2$ is factored, every divisor $u<\sqrt{F/g^2}$ with
the right residues is enumerated, and $Y,Z$ are reconstructed. The solver checks each
factorization by multiplication and the primality of each factor by deterministic Miller--Rabin
in its proven range and recursive Lucas certificates beyond it. No support survives. The only
ordered integer pair found in all these checks is
$(p_5,X,Y,Z)=(9323,1492789,1737377,569858145548897225)$, which satisfies the gap identity but has
$5\mid Z$. An independent rational implementation replayed the $59{,}881$ accepted tiles with
$760{,}764$ box checks; two integer implementations, using the quotient and product forms of
\eqref{eq:hyp}, gave identical scan logs; and a separate prime sieve reconstructed all
sixth-prime counts and the disjoint-coverage ledger. The final audit checks the interval
partition and all candidate and search-case counts; it does not refactor every $F$.

\medskip\noindent\emph{The prefix $(3,5,19,103,1399)$.} Its $15$ residual intervals contain
$2{,}939{,}273$ positions and $122{,}305$ admissible sixth primes. Boxes and the wheel of
Section~\ref{sec:wheel} exclude $2{,}938{,}738$ positions with $214{,}747{,}617$ exact divisions,
from $4{,}785{,}318{,}245$ odd seventh-prime candidates ($730{,}279{,}718$ after the wheel modulo
$2310$). The other $535$ positions are excluded by $26$ complete factorizations whose factors carry
recursively verified Lucas certificates. The only ordered integer pair surviving the wheel,
$(X,Y,Z)=(13691903,\,69754895503,\,45439486443315857647)$, has $181\mid Y$. An independent audit
checks the residue formula of Lemma~\ref{lem:mask} against modular inversion at $1{,}984{,}756$
input pairs, and the verifier reconstructs the rational complement and every tile and scan count;
the scaled endpoint products of the C++ scan are below $2^{110}$.

\medskip\noindent\emph{Wheel replay.} Replaying the frozen strips of the branch $(3,5,19,97)$
with the wheel reproduces all $58{,}880$ scan records, with their ranges and candidate counts,
using $122{,}085{,}027$ instead of $2{,}074{,}492{,}581$ divisions; the two compressed programs
produce identical logs with no divisibility hits.

\subsection{\texorpdfstring{Sector $3,5,17$}{Sector 3, 5, 17}}\label{sec:certs-17}
Every branch of this sector except $p_4=257$ is verified in Lean (Section~\ref{sec:lean17}). The
ledger (Section~\ref{sec:ledger}) records $104$ of the $106$ fourth-prime branches as closed
computationally, all except $263$ and $257$. For $22$ of them the earlier certificates have not
survived; for these, as for branch $263$, we cite the Lean proof.

\medskip\noindent\emph{Envelope.} For eight branches the complete fifth-prime ranges were
regenerated independently from the exact inequalities of Lemma~\ref{lem:prefix}, with primality
and the gcd filters; an independent sieve and a segmented sieve agree on all sixth-prime counts.
\begin{center}\small
\setlength{\tabcolsep}{4pt}\begin{tabular}{lrrrrrrrr}\toprule
$p_4$ & 263 & 269 & 277 & 283 & 337 & 353 & 379 & 397\\\midrule
Fifth-prime ranges & 2014 & 1172 & 786 & 645 & 287 & 254 & 221 & 204\\
Sixth candidates & 8{,}407{,}736 & 3{,}906{,}784 & 1{,}071{,}587 & 995{,}707 & 229{,}580
& 6{,}298{,}901 & 281{,}727 & 1{,}991{,}749\\\bottomrule
\end{tabular}
\end{center}
In total there are $5583$ fifth-prime ranges and $23{,}183{,}771$ sixth-prime candidates. An
initial hybrid scan covered all $495{,}999{,}121$ integer sixth-prime positions of these branches
and deferred $8{,}194{,}472$ admissible primes to the rational certificates.

\medskip\noindent\emph{Branches $337$ and $379$.} These were closed completely by the half-sum
test (Lemma~\ref{lem:halfsum}) and fixed-$X$ rational bands. For $337$ the final $14{,}745$ bands
required $4{,}811{,}987$ candidate tests and $459{,}231$ independent complement nodes; for $379$
the final $1{,}558$ bands required $1{,}096{,}495$ tests and $1{,}420{,}916$ nodes. Both tail
replays agree exactly.

\medskip\noindent\emph{Branches $277$, $283$, $397$ and $269$.} The residual sixth primes of these
branches were closed by rational bands with independent complement audits.
\begin{center}\small
\begin{tabular}{lrrrr}\toprule
$p_4$ & 277 & 283 & 397 & 269\\\midrule
Residual sixth primes & 167{,}724 & 204{,}202 & 258{,}663 & 491{,}113\\
With no retained band & 141{,}823 & 133{,}009 & 250{,}766 & 403{,}724\\
Primary rational nodes & 3{,}777{,}485 & 5{,}348{,}009 & 7{,}361{,}396 & 12{,}290{,}177\\
Independent audit nodes & 5{,}074{,}670 & 5{,}835{,}826 & 11{,}437{,}688 & 15{,}138{,}902\\
Retained bands & 26{,}032 & 71{,}803 & 8{,}894 & 88{,}633\\
Exact tail tests & 851{,}330 & 14{,}998{,}640 & 19{,}021{,}236 & 48{,}547{,}177\\
Surviving integer tails & 0 & 0 & 0 & 0\\\bottomrule
\end{tabular}
\end{center}
For branch $269$ the complement checks use Proposition~\ref{prop:intcert} with GMP integers. In
all four branches two C++ tail implementations and an arbitrary-precision Python replay agree byte
for byte, and the merged input ledgers account for every residual sixth prime.

\medskip\noindent\emph{Branch $353$.} Of its $6{,}298{,}901$ candidates, $4{,}754{,}087$ were
excluded by historical certificates, which were recovered and replayed independently. The
remaining $1{,}523{,}518$ residuals ($1{,}523{,}512$, $3$, $2$ and $1$ for $p_5=929$, $937$, $947$
and $1249$) are excluded by Proposition~\ref{prop:rect} with exact tail scans: $6{,}183$ certified
rectangles, $391{,}428$ retained-band arithmetic records, $1{,}082{,}888$ one-dimensional
complement audit nodes and $7{,}554{,}096{,}037$ enumerated tail positions. The final key
reconciliation checks exact set equality with the residual list. One integer tail pair survived
the coarse filters,
\[
\begin{gathered}
X=84{,}119{,}699,\qquad Y=14{,}189{,}078{,}737=3313\cdot4{,}282{,}849,\\
Z=33{,}270{,}647{,}558{,}102{,}739{,}515{,}867{,}135,
\end{gathered}
\]
and both arithmetic implementations report it. Branch $353$ also contains a genuine gap-three
prime support; it is excluded by exponents (Section~\ref{sec:lean17}).

\medskip\noindent\emph{Regenerated historical branches.} The twelve branches
$p_4\in\{523,547,557,563,569,577,587,593,\allowbreak 599,607,617,619\}$ were regenerated from first principles and
closed again: $1{,}953{,}039$ integer sixth-prime positions, $1{,}488$ complete fifth-prime ranges
and $177{,}379$ admissible sixth primes. Sieve enumeration agrees with independent trial division,
and the exact rational plans, rounded complement checks and three tail replays all pass.

\medskip\noindent\emph{Certificate format and replay.} A plan record is one line
\[
\texttt{p q x nodes k l1 h1 \dots{} lk hk oddCount},
\]
listing the fourth, fifth and sixth primes, a diagnostic node count, the $k$ retained bands
$[l_i,h_i]$ of $Y$ and their total number of odd integers. The verifier recomputes the envelope
$[Y_{\mathrm{lo}},Y_{\mathrm{hi}}]$; rejects malformed records, negative counts, overlapping or
out-of-range bands, and missing or duplicate candidate keys; reconstructs the complement of the
bands; and checks it by the recursion after Proposition~\ref{prop:intcert}, which may use a
different partition from the primary planner and does not trust its node count. Retained bands are
exhausted by exact division or by the half-sum test, choosing the shorter enumeration, and every
surviving pair is checked for ordering, band membership, parity and the gcd filters. The program
\texttt{regenerate.py} reconstructs the prime envelope from first principles, with an optional
trial-division replay, and a merge checker verifies exact candidate-key coverage. A Python
reference checker in arbitrary-precision rational arithmetic reproduces the integer bound
independently.

\subsection{The Fermat prefix}\label{sec:certs-fermat}
For $2^{32}<X<2^{33}$ the exhaustive computation of Section~\ref{sec:residual} was run twice. The
second run, written in PARI/GP~2.17, splits $x=X-2^{32}$ into $1024$ chunks of $2^{22}$ values.
For every $x$ with $\gcd(x,2^{32}-1)\mid3$ and $X$ prime ($133{,}306{,}107$ values of $X$) it
factors $K=Mx^2+Cx+M^2$ of Lemma~\ref{lem:div} with proven primality (\texttt{factor\_proven = 1}),
runs over every divisor allowed by Lemma~\ref{lem:div}, and checks \eqref{eq:gap257} exactly. There
is no pruning. All $1024$ chunks finished, and the run finds the $14$ integer solutions listed in
Section~\ref{sec:residual}. The first run used the cell bound of Lemma~\ref{lem:cell} to skip about
$92.5\%$ of the values of $X$ and factored the rest; it finds the same $14$ solutions. The
scripts, the per-chunk output and the solution list are in the supplementary material~\cite{Zenodo}.

For $X>2^{33}$, the certificate of \texttt{fermat\_two\_B} ($55$ intervals of $R$ and seven tail
caps; Section~\ref{sec:lean2B}) is checked by the Lean kernel and was replayed by two independently
written exact-arithmetic verifiers.

\section{Formal verification in Lean}\label{sec:lean}

All results marked \emph{Lean} in the coverage ledger (Section~\ref{sec:ledger}) are proved in
Lean~4 with Mathlib~\cite{Lean,Mathlib}. The source is public at
\url{https://github.com/Arnav-M10/conjectures}. Every main theorem depends only on the three
standard axioms \texttt{propext}, \texttt{Classical.choice} and \texttt{Quot.sound}, as reported
by \texttt{\#print axioms}. In particular no \texttt{sorry}, no \texttt{native\_decide} and no
additional axioms are used. All computation is carried out by the Lean kernel itself
(\texttt{decide +kernel}), whose natural-number arithmetic is backed by GMP.
We used Lean~4.36.0 with Mathlib at tag \texttt{v4.36.0}. The sector-19 results were checked at
commit \texttt{a077a27} of the branch \texttt{eight-packed}, and the sector-17 results at commit
\texttt{a102acf} of the branch \texttt{eight-17}.

\subsection{Statements}
The four- to seven-prime theorems are
\texttt{Zelinsky.four\_prime\_case}, \texttt{five\_prime\_case},
\texttt{six\_prime\_case} and \texttt{seven\_prime\_case}. For eight primes, a prime
support is a strictly increasing tuple $p_1<\dots<p_8$ of primes together with exponents
$a_1,\dots,a_8$, such that $n=\prod p_i^{a_i}$ is primitive non-deficient and every component
satisfies $p_i^{a_i+1}\ge 2\prod_j p_j$. The eight-prime theorems state that no such support
exists within a given case. For example, \texttt{eight\_third\_ge\_19} covers all supports with
$p_1=3$, $p_2=5$ and $p_3\ge 19$
(in Lean, \texttt{p 0 = 3}, \texttt{p 1 = 5}, \texttt{19 <= p 2}):
\begin{verbatim}
theorem eight_third_ge_19 {p a : Powers 7} (prime : forall i, (p i).Prime)
    (mono : StrictMono p) (prim : PrimitiveNonDeficient (value p a))
    (pos : 0 < a 0)
    (large : forall i, 2 * (Finset.univ.prod p) <= p i ^ (a i + 1))
    (h0 : p 0 = 3) (h1 : p 1 = 5) (h2 : 19 <= p 2) : False
\end{verbatim}
The sector-17 theorem has the same hypotheses with \texttt{h2 : p 2 = 17} and one more,
\texttt{fermat : p 3 $\ne$ 257}.
The companion theorem \texttt{eight\_third\_lt\_17} (hypothesis \texttt{p 2 < 17}) is the
prefix-deficit exclusion of Section~\ref{sec:ledger}: for every $5<p_3<17$ the prefix $(3,5,p_3)$
already satisfies $P_3\ge B_3$, contradicting the survival of the prefix, so not even primality
of $p_3$ is needed.
Here \texttt{Powers 7} is the type of maps $\{0,\dots,7\}\to\mathbb{N}$, \texttt{value p a} is
$\prod_i p_i^{a_i}$, and \texttt{large} is the negation of Zelinsky's bound, i.e.\ the
hypothetical counterexample $M\ge 2R$ of Section~\ref{sec:ledger}.
The main eight-prime theorems are \texttt{eight\_third\_lt\_17} ($p_3<17$),
\texttt{eight\_seventeen} ($p_3=17$, $p_4\ne 257$),
\texttt{eight\_nineteen} ($p_3=19$), \texttt{eight\_third\_ge\_23} ($p_3\ge 23$) and
\texttt{eight\_third\_ge\_19} ($p_3\ge 19$), together with
\texttt{gap\_three} and \texttt{fermat\_two\_B} for the Fermat prefix.
Together they cover every eight-prime support beginning $3,5$ except those with $p_3=17$ and
$p_4=257$.

\subsection{The search tree}
A support is first converted into a \texttt{Branch}: the primes are increasing, the prefix
survives the deficiency inequality, and $p_1=3$. The proof then descends a tree indexed by
prefixes $(p_1,\dots,p_k)$. At each node, an interval for the next prime is cut off from above by
the prefix inequality (\texttt{prefix\_cutoff}) and from below by the gap/gcd constraints. The
primes in that interval are then enumerated by a kernel-checked sieve (\texttt{primesIn}). A leaf
fixes five primes, with product $C$ and doubled totient $D$. It must show that every admissible
sixth prime $t$ in an interval $[\ell,h)$ is \emph{closed}:
\[
\mathrm{Closed}(C,D,t):\quad \neg\exists\, x,q \text{ prime},\ t<x,\ 0<u<v,\quad
uv=BP-3A,\ u+B=xA,\ v+B=qA,
\]
where $P=Ct$, $B=D(t-1)$ and $A=B-P$. A closing record for $t$ consists of a prime factorization
of $BP-3A$ together with, for every divisor pair $(u,v)$ of the right shape, a small divisor
showing that $(u+B)/A$ or $(v+B)/A$ is composite (\texttt{close\_record}).

\subsection{Packed certificates}
The first certificate format listed records as Lean terms. It was correct, but the build output
was about $60$ times the size of the source, roughly 1\,MB of metadata per module, which made the
sector $3,5,19$ infeasible: roughly a terabyte for the branch $p_4=97$ alone. The packed format
(\texttt{Zelinsky/EightPacked.lean}) fixes this:
\begin{itemize}
\item Each record is a single natural-number literal: an 8-bit limb count followed by 32-bit
limbs. The record is decoded by a kernel-evaluated function. The decoder needs no correctness
proof, because soundness is stated for whatever list it returns.
\item A checker \texttt{scan} walks the odd $t$ in a range. A position is skipped if
$1<\gcd(t,G)<t$, where $G$ is the product of the odd primes below $2^{16}$, so $t$ is composite.
No property of $G$ is assumed. Positions failing the gcd condition are also skipped. Every
remaining position must match the next record, which states its own $t$.
\item Primes $q<2^{16}$ are certified by $\gcd\bigl(q,\min(q-1,255)!\bigr)=1$. Larger primes carry
Lucas certificates checked with Mathlib's \texttt{lucasCheck}, with each certificate depending
only on small primes and earlier certificates of the same record.
\end{itemize}
The soundness theorem is
\begin{verbatim}
theorem scan_sound : 3 <= t -> t % 2 = 1 ->
    scan C D G n t recs = true -> RangeClosed C D t (t + 2*n)
\end{verbatim}
Ranges are cut into pieces of 512 positions, checked independently and joined. Two
implementation details matter for kernel performance. First, each record stores its own position,
so the kernel never re-evaluates an accumulated term $t+2+\dots+2$; this changed the cost from
quadratic to linear in the piece length. Second, prime certificates are local to each record
rather than looked up in a shared table. With these choices a record costs about 20\,ms of kernel
time.

\subsection{\texorpdfstring{Sector $3,5,19$}{Sector 3, 5, 19}}
(Here primes are numbered from $p_1=3$ as in the rest of the paper; the Lean code numbers them from \texttt{p 0}.) The fourth prime satisfies $97\le p_4<478$, and $48$ values survive the gcd test.
The tree has $4{,}614$ leaves, split into $6{,}272$ generated certificate modules of at most
$64$ pieces each; the largest leaf ($p_4=103$, $p_5=1399$) has $26{,}737$ pieces. Building them
is $51{,}075$ Lake jobs, about $60$ CPU-hours, and produces $53$\,GB of build output. The build
ran on an Intel Core i9-12900K under WSL2 with $8$ cores and $24$\,GB of memory; the largest
modules use up to about $1$\,GB each.
The branch $p_4=103$, closed computationally by the modular wheel of
Section~\ref{sec:wheel}, is thus also verified independently in Lean.

\subsection{\texorpdfstring{Sector $3,5,17$}{Sector 3, 5, 17}}\label{sec:lean17}
The fourth prime satisfies $257\le p_4<1278$, which gives $152$ primes. For $46$ of them the gcd
condition on the prefix already fails (\texttt{Branch.gcd4}). The remaining $105$ branches other
than the Fermat branch $p_4=257$ are closed by packed certificates, in $21{,}181$ generated leaf
modules joined by balanced trees. The theorem is
\begin{verbatim}
theorem eight_seventeen {p a : Powers 7} (prime : forall i, (p i).Prime)
    (mono : StrictMono p) (prim : PrimitiveNonDeficient (value p a))
    (pos : 0 < a 0)
    (large : forall i, 2 * (Finset.univ.prod p) <= p i ^ (a i + 1))
    (h0 : p 0 = 3) (h1 : p 1 = 5) (h2 : p 2 = 17) (fermat : p 3 != 257) : False
\end{verbatim}
In particular the branches $p_4=263$ and $p_4=353$ are verified in Lean
(compare the ledger in Section~\ref{sec:ledger}).

\medskip\noindent\emph{The exceptional support in branch $353$.}
During generation the certificate search found the support
\[
3\cdot 5\cdot 17\cdot 353\cdot 929\cdot 83{,}635{,}163\cdot 622{,}963{,}013{,}459\cdot
41{,}766{,}098{,}275{,}192{,}573 .
\]
All eight numbers are prime and its radical $R$ satisfies $R-2\varphi(R)=3$ exactly. For the
prefix $(3,5,17,353,929)$ we have $C=83{,}623{,}935$ and $D=83{,}623{,}936$, so $D-C=1$. Since
$\mathrm{Closed}(C,D,t)$ asserts that no gap-three completion exists, no record can close
$t=83{,}635{,}163$; the certificates of that leaf skip this single position. A separate record
(\texttt{Branch.sole}) shows that this $t$ forces the last two primes. The support is then ruled out
by the exponents, as in the seven-prime case: the condition $p_i^{a_i+1}\ge 2R$ forces
$a\ge(93,63,36,17,15,5,3,2)$ coordinatewise, and the number with these exponents, except that the
exponent of $3$ is lowered by one, is non-deficient. It divides every admissible $N$ on this
support properly, so no such $N$ is primitive
(\texttt{Zelinsky/Eight17Support.lean}, theorem \texttt{sole\_support\_excluded}).
This is the eight-prime analogue of the sole seven-prime support
$(3,5,17,353,929,104499937,418600093)$, which shares the prefix $(3,5,17,353,929)$.

\medskip\noindent\emph{Build.}
The sector-17 build ran from 13 to 17 December 2026 on the same machine, with $8$ cores, later
$4$ cores because of memory. It produced about $33$\,GB of \texttt{.olean} files. The final joins
and the assembly module \texttt{Zelinsky.Eight17} import every leaf module, so with $14$\,GB of
memory available to WSL2 they were limited by disk reads: the join of the largest branch
($p_4=929$, $2{,}552$ pieces) took about four hours, the assembly about one hour, and the
axiom audit about fifty minutes. The total CPU time of the sector-17 build was not measured.

\subsection{\texorpdfstring{The Fermat prefix above $2B$}{The Fermat prefix above 2B}}\label{sec:lean2B}
For the prefix $3,5,17,257,65537$ put $B=2^{32}$, let $X<Y<Z$ be the last three primes and
$R=(B-1)XYZ$, so that gap three reads $(B-1)XYZ-B(X-1)(Y-1)(Z-1)=3$. The theorem
\texttt{Zelinsky.FermatTwoB.fermat\_two\_B} excludes $X>2B$, with no upper cutoff; it supersedes
\texttt{fermat\_tail\_unconditional} ($X\ge 2.439B$). Write $\tau_p=R/p^{a_p+1}\le 1/2$.
Deleting one copy of $j\in\{3,5\}$ (\texttt{deletion\_at}) shows that it suffices to prove
$\sum_p\tau_p+(j-1)\tau_j\le 3$ for $j=3$ or $j=5$.
\begin{itemize}
\item \emph{Geometry.} With $\Delta=(X-B)(Y-B)-B(B-1)$ one has $\Delta Z=B(X-1)(Y-1)-3$, and
$X\ge 2B+1$, $Y\ge X+2$ give $\Delta\ge 5B+3$, so $Z<XY/5$ and $7B^4<R<8B^5$. Moreover
$X\ge 11B/4$ implies $R<30B^4$, $Y\ge 3B$ implies $R<36B^4$, and $Z>3B-2$.
\item \emph{Tail.} In seven bands of $r=R/B^4$ (endpoints $30$, $81/2$, $100$, $10^5$, $10^9$,
$B$, $8B$) the exponents of $X$, $Y$, $Z$ are forced up, and $\tau_X+\tau_Y+\tau_Z$ is bounded by
$1.340$, $0.841$, $0.342$, $0.010$, $0.520$, $0.064$ and $0.501$ (\texttt{tail\_bound}).
\item \emph{Prefix.} A certificate of $55$ intervals of $R$ fixes the least admissible
exponents of $3,5,17,257,65537$ on each interval, chooses $j$, and bounds the prefix part by the
band's cap; the kernel checks it with \texttt{decide +kernel} in about $20$ seconds
(\texttt{Cert.rows}, \texttt{row\_sound}, \texttt{chain\_find}).
\end{itemize}
Every total is below $3$ (the largest is $2.9765$ with the stated caps), so $N/3$ or $N/5$ is
non-deficient. The argument was found with the help of an AI system; the certificate was
replayed by two independently written exact-arithmetic verifiers before formalization.

\subsection{Reproducibility}
The generated certificate modules are not stored in git. They are produced deterministically by
\texttt{scripts/generate\_eight\_certificate.py}, which uses GNU \texttt{factor} only to
\emph{find} factorizations; every factorization and primality claim is rechecked by the kernel.
The scripts \texttt{scripts/build\_sector19.sh} and \texttt{scripts/build\_sector17.sh} regenerate
the certificates of each sector, build them and print the axioms of its theorems on a Linux machine.
Sector 19 needs about $60$ CPU-hours and $55$\,GB of disk. Sector 17 needs considerably more time,
and it needs fast storage or enough memory to hold its $33$\,GB of build output for the final joins.

\section{Coverage ledger}\label{sec:ledger}

Let $N=\prod_{i=1}^{8}p_i^{a_i}$ be primitive non-deficient, with $p_1<\dots<p_8$,
$R=\operatorname{rad}(N)$ and $M=\min_i p_i^{a_i+1}$. We consider a hypothetical counterexample
$M\ge 2R$. For $p_1=3$ the gap-three reduction gives $R-2\varphi(R)=3$.

For any proper prefix put $P_j=\prod_{i\le j}p_i$, $B_j=2\prod_{i\le j}(p_i-1)$ and
$A_j=B_j-P_j$. Then $A_{j+1}=p_{j+1}A_j-B_j$ and $A_8=-3$. For the prefixes $(3,5,7)$,
$(3,5,11)$ and $(3,5,13)$ we have $A_3=-9,-5,-3$, respectively. Since $B_3>3$, every further
extension has deficit strictly below $-3$. Hence $p_3\ge 17$ when $(p_1,p_2)=(3,5)$.

\medskip
\noindent Status: \emph{Lean} = machine-checked, standard axioms only; \emph{Comp} = exact
computation with independent replay; \emph{Cond} = under the stated auxiliary hypotheses;
\emph{Open} = not yet closed.

{\small
\begin{longtable}{>{\raggedright\arraybackslash}p{3.4cm}>{\raggedright\arraybackslash}p{6.0cm}>{\raggedright\arraybackslash}p{4.6cm}}
\toprule
Case & Mathematical / computational status & Lean status \\
\midrule
\endhead
$N$ even & Zelinsky, Proposition~6 & not formalized \\
$p_1\ge 7$ & abundancy product $<2$ & not formalized \\
$p_1=5$; or $p_1=3$, $p_2\ge 7$ & closed by combined exact search: 15{,}960 six-prime prefixes,
8{,}005 factorizations, no surviving support; independently replayed (Comp;
Section~\ref{sec:certs-other}) & not formalized \\
$(3,5)$, $p_3\in\{7,11,13\}$ & prefix-deficit exclusion (above) & Lean: \texttt{eight\_third\_lt\_17} \\
$(3,5)$, $p_3\ge 37$ & closed & Lean: \texttt{eight\_third\_ge\_23} \\
$(3,5,23)$, $(3,5,29)$ & closed & Lean: \texttt{eight\_third\_ge\_23} \\
$(3,5,19)$ & all 48 fourth-prime branches closed; independent replay (Comp) &
Lean: whole sector (\texttt{eight\_nineteen}; with the sectors above,
\texttt{eight\_third\_ge\_19}) \\
$(3,5,17)$, $p_4\ne 257$ & 104 of 106 fourth-prime branches closed computationally; $p_4=263$ is closed in Lean, and $p_4=257$ is treated below.
Branch 353: all 1{,}523{,}518 inherited residuals excluded by rectangular certificates (Comp);
the complementary 4{,}754{,}087 historical exclusions were recovered and replayed
independently (Comp). Branch 263 and the 22 closures reported earlier without surviving certificates are
cited from Lean &
Lean: every branch except 257, including 263 and 353
(\texttt{eight\_seventeen}, Section~\ref{sec:lean17}). Branch 353 contains one gap-three support,
excluded by exponents \\
$(3,5,17,257)$, $p_5\ne 65537$ & $p_5\le 262{,}139$ (Lemma~\ref{lem:257range}). All $16{,}457$ primes
$65{,}539\le p_5\le 262{,}139$ closed by the divisor method of Section~\ref{sec:residual} (Comp, pruned:
two independent implementations sharing the deletion bound); at least $24$ integer solutions of
gap three, each with $p_7$ or $p_8$ composite. Earlier partial coverage: 7{,}429 of 11{,}538
fifth-prime ranges & not formalized \\
Fermat prefix $(3,5,17,257,65537)$ & with $B=2^{32}$: $p_6>2B$ excluded (Section~\ref{sec:lean2B}; two independent exact verifiers); $p_6=2B$ is composite.
$B<p_6<2B$ closed by the divisor method (Comp, exhaustive: two independent runs, one with no
pruning; exactly $14$ integer solutions of gap three, each with $p_8$ composite) &
gap three and $p_6>2B$ in Lean (\texttt{gap\_three}, \texttt{fermat\_two\_B}, which
supersedes \texttt{fermat\_tail\_}\allowbreak\texttt{unconditional}); $B<p_6<2B$ not formalized \\
\bottomrule
\end{longtable}
}

The branch $p_4=257$ of sector $17$ is not synonymous with the exact Fermat prefix $p_5=65537$;
the two rows above split it. Earlier partial results on the Fermat prefix (bounded intervals of
$a=p_6-B$) are superseded by the complete treatment of $B<p_6<2B$ and are not used.

\medskip\noindent\emph{Verification labels.} \emph{Lean}: checked by the Lean kernel, with the
axiom audit of Section~\ref{sec:lean}. \emph{Comp, exhaustive}: every candidate is factored and
tested exactly, and the computation was reproduced by independently written code.
\emph{Comp, pruned}: some regions are excluded by the exact deletion bound (Lemma~\ref{lem:cell})
instead of being searched; two independent implementations agree, but both rely on that bound, and
the number of integer solutions inside pruned regions is not determined.

\section{The branch \texorpdfstring{$3,5,17,257$}{3, 5, 17, 257}}\label{sec:residual}
In this section $(p_1,p_2,p_3,p_4)=(3,5,17,257)$, $q=p_5$, and $X<Y<Z$ are $p_6,p_7,p_8$. Put
$P_5=65535q$, $B_5=65536(q-1)=2\varphi(P_5)$ and $d=B_5-P_5=q-65536$, so $d\ge 1$; the Fermat prefix
is $q=65537$, $d=1$, $B_5=2^{32}$. Gap three reads
\begin{equation}\label{eq:gap257}
P_5XYZ-B_5(X-1)(Y-1)(Z-1)=3.
\end{equation}

\begin{lemma}[symmetric form]\label{lem:sym}
Let $a=dX-B_5$, $b=dY-B_5$, $c=dZ-B_5$, $M=B_5P_5$ and $C=M(2B_5-d)-3d^2$. Then
\[
abc-M(a+b+c)-C=-d^2\bigl(P_5XYZ-B_5(X-1)(Y-1)(Z-1)-3\bigr),
\]
so \eqref{eq:gap257} is equivalent to $abc-M(a+b+c)=C$. Moreover $1\le a<b<c$ and $a<2B_5$.
\end{lemma}
The identity is a direct expansion (the shift by $B_5/d$ removes the pairwise terms). For $a\ge 1$:
$a=dX-B_5$ is the deficit $2\varphi-P$ of the six-prime prefix, and if it were $\le 0$ the deficits
of the seven- and eight-prime prefixes would be below $-3$. From $a<b<c$ one gets
$a^3<3Ma+C$, which forces $a<2B_5$.

\begin{lemma}\label{lem:257range}
$q\le 262{,}139$.
\end{lemma}
\begin{proof}
$X\ge q+2$ and $a<2B_5$ give $(q-65536)(q+2)<3\cdot 65536(q-1)$, that is
$q^2-262142q+65536<0$, so $q\le 262141$; and $262141=11\cdot 23831$.
\end{proof}

\begin{lemma}[divisor parametrisation]\label{lem:div}
Fix $a\ge 1$ and put $K=Ma^2+Ca+M^2$. The integer solutions $a<b<c$ of $abc-M(a+b+c)=C$
correspond exactly to the divisors $\Delta$ of $K$ with
\[
\Delta\equiv K/\Delta\equiv -M\pmod a,\qquad a^2-M<\Delta<\sqrt K,
\]
via $\Delta=ab-M$ and $K/\Delta=ac-M$.
\end{lemma}
\begin{proof}
$(ab-M)(ac-M)=a\bigl(abc-M(b+c)\bigr)+M^2$, which equals $K$ exactly when $abc-M(a+b+c)=C$.
The inequalities express $b>a$ and $b<c$, and $\Delta>0$ because $ab<M$ would make the left side
negative.
\end{proof}
In the Fermat case $a=X-2^{32}$, $M=2^{32}(2^{32}-1)$, and Lemma~\ref{lem:div} is the factorisation
$(sx-A)(sy-A)=AP-3s$ of the second author written symmetrically. For $q\ne 65537$ one also needs
$b\equiv c\equiv -B_5\pmod d$ so that $Y$ and $Z$ are integers.

\medskip\noindent\emph{Why integrality is needed.} The real relaxation is feasible: at the rational
point with
\[
X-2^{32}=3{,}143{,}945{,}423\quad(X\approx 1.732\cdot 2^{32}),\qquad
\Delta=11{,}022{,}328{,}427{,}660{,}271{,}377,
\]
with exponents $a_p=(84,57,32,16,8,4,3,3)$, gap three,
the bound $p^{a+1}\ge 2R$ and every deletion inequality hold exactly. So no argument by bands or
boxes in real variables can close the Fermat range $2^{32}<X<2^{33}$; this is why the interval
enclosures of the second author leave residual boxes along the whole curve.

\begin{lemma}[cell bound]\label{lem:cell}
On a cell $a\in[a_0,a_1]$, $\Delta\in[\Delta_0,\Delta_1]$, Lemma~\ref{lem:div} gives explicit
rational intervals for $Y$, $Z$ and $R$. For each prime $p$ of the support let $e_p$ be the least
exponent with $p_{\max}^{e_p}\ge 2R_{\min}$; then every point of the cell has
$\tau_p=R/p^{a_p+1}\le\min\bigl(\tfrac12,R_{\max}/p_{\min}^{e_p}\bigr)$. If for some deleted prime $j$
the resulting bound on $\sum_p\tau_p+(p_j-1)\tau_j$, with $p_j$ replaced by its upper endpoint on the cell when it is $Y$ or $Z$, is at most $3$, no counterexample has
$(a,\Delta)$ in the cell, whatever the primality of $Y$ and $Z$.
\end{lemma}

\medskip\noindent\emph{The Fermat prefix, $2^{32}<X<2^{33}$} (Comp, exhaustive). The gcd sieve
$\gcd(X-2^{32},2^{32}-1)\mid 3$ leaves $133{,}306{,}107$ primes $X$. Two independent runs examined
all of them (Section~\ref{sec:certs-fermat}). The first used Lemma~\ref{lem:cell} to skip about $92.5\%$ of $X$ and factored the
rest. The second, written separately in PARI/GP, factors $K$ for every $X$ with proven primality,
with no pruning, and checks \eqref{eq:gap257} exactly for every divisor. Both find exactly the
same $14$ integer solutions, with
\[
\begin{aligned}
X-2^{32}\in\{&937,\ 23727,\ 54333,\ 145563,\ 189001,\ 1417101,\ 2800551,\ 3817317,\\
&10053603,\ 30101931,\ 98265607,\ 109888287,\ 1243826631,\ 1823313153\},
\end{aligned}
\]
and in each of them $Z$ is composite. With \texttt{fermat\_two\_B} ($X>2^{33}$) and $X=2^{33}$
composite, the Fermat prefix is closed.

\medskip\noindent\emph{The remaining fifth primes, $65{,}539\le q\le 262{,}139$} (Comp, pruned).
Two independent implementations cover all $16{,}457$ primes $q$. In both, when the deleted prime
in Lemma~\ref{lem:cell} is $Y$ or $Z$, the factor $p_j-1$ is taken at the upper endpoint of the cell,
and the second evaluates the bound in exact rational arithmetic. The second examined all
$600{,}554{,}497$ positions left by the sieve, searching $2{,}816{,}204$ of them exhaustively and
the rest through its own implementation of Lemma~\ref{lem:cell}. Neither finds a counterexample.
Together they find $24$ distinct integer solutions of \eqref{eq:gap257}, each with $Y$ or $Z$
composite; for example $(q,X,Y,Z)=(82613,338423,5017223,27833113171945)$ with
$Y=373\cdot 13451$ and $5\mid Z$. Since solutions inside pruned cells need not be found, this is a
lower bound for the number of integer solutions. Both implementations rely on
Lemma~\ref{lem:cell}; a replay without pruning, as was done for the Fermat prefix, has not been
carried out.
The second implementation decides the primality of factors of $65$ to $128$ bits with FLINT and
takes those answers as proven, without separate primality certificates; for these factors it
relies on FLINT's primality proving. The solution lists, scripts and checksums are in the
supplementary material~\cite{Zenodo}.

\section*{Acknowledgements}
We thank Joshua Zelinsky for the original conjecture and for helpful correspondence.

\medskip\noindent\emph{Use of AI-assisted tools.}
During the preparation of this manuscript, the authors used ChatGPT (OpenAI, GPT-6 and GPT-6.2) as
a supplementary research and editorial tool to assist with exploratory analysis, edge-case testing,
symbolic consistency checks, debugging, verification scripts, and the refinement of mathematical
exposition.

The authors developed the core algorithms and proof-search methodology, including the extensive
use of Python for computational proof checks. All mathematical arguments, computational results,
references, and conclusions relating to their contributions were independently reviewed and
verified by the authors.

The authors take full responsibility for their contributions to the manuscript.

\bibliographystyle{amsplain}

\end{document}